\documentclass[12pt]{article}
\usepackage[utf8]{inputenc}
\usepackage{amsmath,amsthm}
\usepackage{amssymb}
\usepackage{enumerate}

\theoremstyle{definition}

\newtheorem{thm}{Theorem}[section]
\newtheorem{cor}[thm]{Corollary}
\newtheorem{lem}[thm]{Lemma}
\newtheorem{prop}[thm]{Proposition}

\numberwithin{equation}{section}

\usepackage[top=2cm, bottom=2cm, left=2cm, right=2cm]{geometry}

\newcommand{\ZZ}{\mathbb{Z}}

\newcommand{\RR}{\mathbb{R}}
\newcommand{\CC}{\mathbb{C}}
\newcommand{\HH}{\mathbb{H}}

\begin{document}

\title{A Hardy-type uncertainty principle for spectrum of the Heisenberg group associated with the action of the indefinite unitary group}
	
\author{Isolda E. Cardoso\\
Facultad de Ciencias Exactas, Ingeniería y Agrimensura - UNR\\
	E-mail: isolda@fceia.unr.edu.ar}
	
\date{}
	
\maketitle

\begin{abstract}
We establish a Hardy-type uncertainty principle for the spectrum of the Heisenberg group associated with the action of the indefinite unitary group. The proof uses the Tengstrand transform to reduce the problem to a one-dimensional Hardy estimate for Laguerre expansions, which in turn follows from the classical Hermite case. As a consequence, we obtain a corresponding result for invariant tempered distributions, and demonstrate the sharpness of the critical threshold through the explicit construction of non-trivial extremals.
\end{abstract}
	
\section{Introduction} 

The classical Hardy uncertainty principle states that if $f$ is a measurable function on $\RR^n$ and $\widehat f$ denotes its Fourier transform, then
$$	|f(x)|\le C e^{-a|x|^2},\qquad |\widehat f(\xi)|\le C e^{-b|\xi|^2},\qquad ab>\tfrac14$$ 
force $f\equiv0$.

Several versions of Hardy's uncertainty principle have been established in the setting of the Heisenberg group and other Lie groups. Astengo, Cowling, Di Blasio and Sundari \cite{ACDS} proved Hardy-type uncertainty principles for two-step nilpotent Lie groups and for $NA$ harmonic groups. In the first case the frequency (spectral) side is described through the operator-valued group Fourier transform, while in the second one it is formulated in terms of the Fourier--Helgason transform. In both settings is assumed Gaussian decay on the function and on its spectral transform.
For the Heisenberg group $\mathbb{H}_n$, Thangavelu \cite{Th} proved a Hardy-type uncertainty principle formulated in terms of the group Fourier transform and the sublaplacian heat kernel. When restricted to $U(n)$-invariant functions, this result admits a natural reinterpretation in the language of the Gelfand pair $(\mathbb{H}_n, U(n))$ and its associated spherical transform $\mathcal{G}$. More precisely, let $f$ be a $U(n)$-invariant function on $\mathbb{H}_n$. If $f$ satisfies the spatial decay condition
$$|f(z,t)| \le C e^{-a d_K(z,t)^2}, \qquad (z,t) \in \mathbb{H}_n,$$
where $d_K(z,t) = (|z|^4 + 16t^2)^{1/4}$ denotes the Kor\'anyi norm, and its spherical transform satisfies
$$|\mathcal{G}f(\lambda,k)| \le C e^{-b |\lambda|(2k+n)}, \qquad (\lambda,k) \in (\mathbb{R} \setminus \{0\}) \times \mathbb{N}_0,$$
then
$$ab > \frac{1}{4} \quad \Longrightarrow \quad f \equiv 0.$$
The equivalence between the original formulation and this Gelfand-pair reinterpretation relies on the diagonal structure of the group Fourier transform for radial functions. For each parameter $\lambda \in \mathbb{R} \setminus \{0\}$, the scaled Hermite operator $H(\lambda) = -\Delta_x + |\lambda|^2 |x|^2$ on $L^2(\mathbb{R}^n)$ has spectrum with eigenvalues $|\lambda|(2k+n)$, $k \in \mathbb{N}_0$, and associated eigenspaces $\mathcal{H}_k$. Since $f$ is $U(n)$-invariant, Schur's Lemma implies that the group Fourier transform operator $\widehat{f}(\lambda)$ preserves each irreducible $U(n)$-module $\mathcal{H}_k$ and acts on it as a scalar multiple of the identity:
$$\widehat{f}(\lambda)\Big|_{\mathcal{H}_k} = \mathcal{G}f(\lambda, k) \, I_{\mathcal{H}_k}.$$
Therefore, the pointwise decay of the spherical transform $\mathcal{G}f(\lambda, k)$ reflects the spectral decay of the operator $\widehat{f}(\lambda)$ with respect to the eigenvalues of the sublaplacian (see Sections 2.4 to 2.6 of \cite{Th}).

This note addresses the corresponding question for the pair $(\HH_n,U(p,q))$, $p+q=n$, $p,q>0$, with group multiplication defined with respect to the indefinite Hermitian form of signature $p,q$ and $U(p,q)$ acts on $\HH_n=\CC^n\times\RR$ by automorphisms. Since $U(p,q)$ is non-compact, $(\HH_n,U(p,q))$ is a generalized Gelfand pair in the sense of Van Dijk--Mokni, and the harmonic analysis governing it was developed by Godoy and Saal \cite{GS1,GS2,GS3}. For $f\in\mathcal{S}(\HH_n)$ one has the Plancherel decomposition
\begin{align}
	\label{eq:inversion}
	f &= \sum_{k\in\mathbb Z}\int_{-\infty}^{\infty} f*S_{\lambda,k}\,|\lambda|^n\,d\lambda ,\\
	\|f\|_{L^2(\HH_n)}^2 &= \sum_{k\in\mathbb Z}\int_{-\infty}^\infty \|f*S_{\lambda,k}\|^2_{H_{\lambda,k}}\,|\lambda|^n\,d\lambda,
\end{align}
where $S_{\lambda,k}$ are the spherical distributions associated with the generalized Gelfand pair $(\HH_n,U(p,q))$.  The spherical transform of $f$ is then given by $\mathcal{G}f(\lambda,k):=\langle f,S_{\lambda,k}\rangle$. The explicit formulation for these spherical distributions are contained in the works of Godoy and Saal \cite{GS1, GS2, GS3, GS4}. These formulations involve the so-called Tengstrand transform $N$ which maps $U(p,q)$-invariant functions on $\mathbb{H}_n$ to functions on $\mathbb{R}$
As we pointed out before, the formulation given by Thangavelu in \cite{Th} involves the spatial decay in terms of the sublaplacian heat kernel, which in the setting of the generalized Gelfand pair $(\mathbb{H}_n,U(p,q))$ doesn't exist, since the heat equation is ill-posed. Nonetheless,  Motivated by the decomposition above and by the interpretation of the Hardy uncertainty principle for the Gelfand pair $(\HH_n,U(n))$, we propose the following Hardy-type uncertainty principle.
\begin{thm}\label{thm:main}
Let $f\in\mathcal{S}(\HH_n)$. Suppose that there exist constants $a,b>0$ such that
\begin{equation}\label{hip.spatial.decay}
	|f(z,t)|\le Ce^{-a d(z,t)^2},\qquad (z,t)\in\HH_n,
\end{equation}
where $d(z,t)=(B(z)^2+16t^2)^{1/4}$, and
\begin{equation}\label{hip.spectral.decay}
	|\mathcal{G}f(\lambda,k)|\le Ce^{-b|\lambda|\phi(k)},\qquad (\lambda,k)\in\Sigma^{\ast},
\end{equation}
where $\phi(k)=|2k+p-q|$. If
\begin{equation}\label{eq:threshold}
	ab>\frac14,
\end{equation}
then $Nf\equiv0$.
\end{thm}

The main tool for the proof is the Tengstrand 
transform, which reduces the analysis of $U(p,q)$-invariant objects on $\HH_n$ to a one-dimensional problem in the variable $\tau$ associated 
with the indefinite form. Under this reduction, the spherical transform of a function $f\in\mathcal{S}(\HH_n)$ becomes an expansion in Laguerre functions $\mathcal{L}_k^{0}$ of the partial Fourier transform of $Nf$ in the central variable, as given by the inversion formula of Godoy and Saal \cite{GS1,GS4}. The spatial decay hypothesis \eqref{hip.spatial.decay} then translates into exponential decay of $Nf$ in the variable $\sqrt{\tau^2+16t^2}$, while the spectral decay \eqref{hip.spectral.decay} controls the coefficients of the Laguerre expansion. The proof is completed by a one-dimensional Hardy uncertainty principle for Laguerre expansions, which we deduce from the classical Hermite case in the plane by identifying the radial Hermite functions of $\RR^2$ with the Laguerre functions of parameter $\alpha=0$. The distributional version for $U(p,q)$-invariant 
tempered distributions follows from the homeomorphism between 
$\mathcal{H}_n'$ and $\mathcal{S}'(\HH_n)^{U(p,q)}$established by Tengstrand \cite{T}.

The paper is organized as follows. In Section \ref{sec:prelim} we recall the basic facts on the Heisenberg group associated with the indefinite Hermitian form of signature $(p,q)$, the action of $U(p,q)$, and the description of the spherical eigendistributions $S_{\lambda,k}$ in terms of the Tengstrand transform. In Section \ref{sec:proof} we prove the main theorem: we first establish the decay estimates for $Nf$ and its partial Fourier transform, then derive the one-dimensional Hardy principle for Laguerre expansions from the Hermite case, and finally combine these ingredients with the inversion formula to obtain the vanishing of $Nf$ and the corresponding statement for invariant tempered distributions. 
Finally, we discuss the geometric obstructions of the critical threshold $ab=1/4$ in the indefinite setting and provide an explicit non-trivial function to demonstrate the sharpness of our estimates.
	
\section{Preliminaries}\label{sec:prelim}
	
\subsection{The Heisenberg group}
Let $\HH_n=\mathbb C^n\times\mathbb R$, with $n=p+q$, $p,q>0$ denote the $(2n+1)$-dimensional Heisenberg group associated with group law given by
\begin{equation*}
	(z,t)(z',t')=	\left(	z+z',
	t+t'-\frac12\operatorname{Im}B(z,z')
	\right),
\end{equation*}
where the indefinite Hermitian form $B$ is defined on $\CC^n \times\CC^n$ as
\begin{equation*}
	B(z,z')	=	\sum_{j=1}^{p}z_j\overline{z'_j}	-	\sum_{j=p+1}^{n}z_j\overline{z'_j}.
\end{equation*}
We write $B(z):=B(z,z)$ for the associated quadratic indefinite form. The indefinite unitary group
$$ U(p,q) = \{g\in GL(n,\mathbb C):B(gz,gz')=B(z,z') \} $$
acts on $\HH_n$ by automorphisms via $g\cdot(z,t)=(gz,t)$.
The left-invariant vector fields
\begin{equation*}
	X_j=\partial_{x_j}-\frac12y_j\partial_t,\qquad
	Y_j=\partial_{y_j}+\frac12x_j\partial_t,\qquad
	T=\partial_t,
\end{equation*}
$j=1,\dots,n$ generate the Lie algebra $\mathfrak h_n$.
	
The second-order operator
\begin{equation*}
	L=	\sum_{j=1}^{p}(X_j^2+Y_j^2)	- 	\sum_{j=p+1}^{n}(X_j^2+Y_j^2)
\end{equation*}
belongs to the algebra $\mathcal{U}^U(p,q)$ of left-invariant differential operators on $\HH_n$ which commute with the action of $U(p,q)$ and, together with $T$, generates this algebra. Their joint eigendistributions are the spherical distributions and correspond to the spherical irreducible unitary representations which were determined in \cite{W}, namely the trivial representation, a family $\{\phi_{\sigma}\}$ parametrized by $\sigma\in\mathbb{R}$ and a family  $\{\pi_{\lambda,k}\}_{(\lambda,k)\in(\mathbb R\setminus\{0\})\times\mathbb Z}$. The corresponding $U(p,q)$-invariant tempered eigendistributions are the families $\{S_\sigma\}$ and $\{S_{\lambda,k}\}$. Their eigenvalues define the spectrum, known as the Heisenberg fan: $$\Sigma=\{(\lambda,(2k+p-q)|\lambda|):\lambda\in\mathbb R\setminus\{0\}, k\in\mathbb Z\} \cup \{(0,\sigma): \sigma\in\mathbb{R}\} = \Sigma^{\ast} \cup \Sigma_0.$$
	
For the details of the above constructions we refer to the works \cite{GS1,GS2,GS3} and the references therein.
	
\subsection{The Tengstrand transform and the spherical eigendistributions}
In order to describe the family of eigendistributions $\{S_{\lambda,k}\}$, we follow Tengstrand's construction from \cite{T}. We introduce bipolar coordinates on $\mathbb C^n$. Writing $u=(x_1,y_1,\ldots,x_p,y_p), \qquad
v=(x_{p+1},y_{p+1},\ldots,x_n,y_n)$,	we define
$$\tau=\sum_{j=1}^{p}(x_j^2+y_j^2)-\sum_{j=p+1}^{n}(x_j^2+y_j^2), \qquad
\rho=\sum_{j=1}^{n}(x_j^2+y_j^2).$$
Then
$$u=\left(\frac{\rho+\tau}{2}\right)^{1/2}\omega_u,\qquad
v=\left(\frac{\rho-\tau}{2}\right)^{1/2}\omega_v,$$
where $\omega_u\in S^{2p-1}$ and $\omega_v\in S^{2q-1}$. In these coordinates, integration on $\mathbb C^n$ is given by
\begin{align*}
	\int_{\mathbb C^n}f(z)\,dz
	&=	\int_{-\infty}^{\infty}
		\int_{\rho>|\tau|}	\int_{S^{2p-1}\times S^{2q-1}}
		f\left(		\left(\frac{\rho+\tau}{2}\right)^{1/2}\omega_u,
		\left(\frac{\rho-\tau}{2}\right)^{1/2}\omega_v
		\right) \\
	&\qquad\times (\rho+\tau)^{p-1}	(\rho-\tau)^{q-1}
		\,d\omega_u\,d\omega_v\,d\rho\,d\tau .
\end{align*}
	
For $f\in\mathcal S(\mathbb R^{2n})$ we define
$$Mf(\rho,\tau)=\int_{S^{2p-1}\times S^{2q-1}}
f\left(	\left(\frac{\rho+\tau}{2}\right)^{1/2}\omega_u,
	\left(\frac{\rho-\tau}{2}\right)^{1/2}\omega_v
	\right)	\,d\omega_u\,d\omega_v,$$
and
$$Nf(\tau)=\int_{|\tau|}^{\infty}	Mf(\rho,\tau)(\rho+\tau)^{p-1}(\rho-\tau)^{q-1}	\,d\rho.$$
	
Let $\mathcal H_n$ denote the space of functions $\varphi:\mathbb R\to\mathbb C$ of the form $\varphi(\tau)=\varphi_1(\tau)+\tau^{\,n-1}\varphi_2(\tau)H(\tau),$	where $\varphi_1,\varphi_2\in\mathcal S(\mathbb R)$ and $H$ denotes the Heaviside function. Tengstrand proved that $\mathcal H_n$, endowed with a suitable topology, is a Fr\'echet space. The same arguments show that the maps
$$N:\mathcal S(\mathbb R^{2n}\setminus\{0\})\longrightarrow\mathcal S(\mathbb R),\qquad	N:\mathcal S(\mathbb R^{2n})\longrightarrow\mathcal H_n,$$
are continuous and surjective.
	
Moreover, if $\mu\in\mathcal S'(\mathbb R^{2n})^{U(p,q)}$, then there exists a unique distribution $T\in\mathcal S'(\mathbb R)$ such that
$$\langle\mu,f\rangle=\langle T,Nf\rangle,\qquad
f\in\mathcal S(\mathbb R^{2n}\setminus\{0\}).$$
If $N':\mathcal H_n'\to\mathcal S'(\RR^{2n})^{U(p,q)}$ denotes the adjoint of $N$, then $N'$ is a homeomorphism. Finally, if $f\in\mathcal S(\HH_n)$, we define
$$Nf(\tau,t)=N(f(\cdot,t))(\tau).$$

Let us recall from \cite{GS2} the explicit formulas for the family of spherical distributions $S_{\lambda,k}$, $\lambda\in\RR$, $\lambda\neq 0$, $k\in\ZZ$. First we have that 
\begin{equation}\label{S_lk}
	S_{\lambda,k}=e^{-i\lambda t}\otimes F_{\lambda,k},
\end{equation}
where $F_{\lambda,k}\in\mathcal S'(\mathbb C^n)^{U(p,q)}$ are described as follows. For $g\in\mathcal S(\mathbb C^n)$, $\lambda\neq0$, and $k\in\mathbb Z$,
\begin{align}
	\mbox{if }k\ge0,\qquad	\langle F_{\lambda,k},g\rangle
		&=	\left\langle(L_{k-q+n-1}^{0}H)^{(n-1)},
		\tau\mapsto	\frac{2}{|\lambda|}	e^{-\tau/2}		Ng\;\left(\frac{2\tau}{|\lambda|}\right)
		\right\rangle,		\label{Flambdak>0}\\
	\mbox{if }k<0,\qquad\langle F_{\lambda,k},g\rangle
		&=	\left\langle(L_{-k-p+n-1}^{0}H)^{(n-1)},
		\tau\mapsto	\frac{2}{|\lambda|}	e^{-\tau/2}
		Ng\;\left(-\frac{2\tau}{|\lambda|}\right)
		\right\rangle.	\label{Flambdak<0}
\end{align}

\section{Proof of the Main Theorem}\label{sec:proof}

\subsection{Decay estimates and holomorphic etxension}
	
	For the spatial decay hypothesis \eqref{hip.spatial.decay} in the Main Theorem \eqref{thm:main}, and throughout the paper,  we use the Koranyi pseudo-norm defined as
	\begin{equation}
		d(z,t)=(B(z)^2+16t^2)^{\frac{1}{4}}, 
	\end{equation}
	which is homogeneous of degree 1: $d(rz,r^2t)=rd(z,t)$, $r>0$. With this assumption we can also obtain a decay estimate for the Tengstrand transform:

	\begin{lem}\label{lem:Nf_decay} Let $f\in\mathcal{S}(\HH_n)$ and $a>0$ such that for every $(z,t)\in\HH_n$ the spatial decay \eqref{hip.spatial.decay} holds. Then, given $0<\epsilon<a$, there exists $C_\epsilon>0$ such that for every $(\tau,t)\in\mathbb{R}^2$ we have
		\begin{equation}\label{Nf.decay}
			|Nf(\tau,t)| \le  C_\epsilon e^{-(a-\epsilon)\sqrt{\tau^2+16t^2}}.
		\end{equation}
	\end{lem}
	
	\begin{proof}
		Let $(\tau,t)\in\mathbb{R}^2$. Assume without loss of generality that $0 < \epsilon < \min\{1,a\}$. Let $S:=\sqrt{\tau^2+16t^2}$. Since $f\in\mathcal{S} (\HH_n)$, if $m>n-1$ there is $C_m>0$ such that 
		$$|f(z,t)| \le C_m \frac{1}{(1+\rho)^{m}},$$ 
		where $\rho=|z|^2$. Thus, 
		$$|f(z,t)| \le \min\{ C e^{-aS},\, C_m(1+\rho)^{-m}\}.$$
		Recalling the definition of $Nf$, the measure of $S^{2p-1}\times S^{2q-1}$ can be absorbed into the constants $C$ and $C_m$. Using the volume estimate $(\rho+\tau)^{p-1}(\rho-\tau)^{q-1} \le 2^{n-2}(1+\rho)^{n-2}$ for $\rho>|\tau|$, we get 
		$$ |Nf(\tau,t)| \le 2^{n-2} \int_{|\tau|}^{\infty} \min\{ C e^{-aS},\, C_m(1+\rho)^{-m}\} (1+\rho)^{n-2}\,d\rho.$$
		Using the inequality $\min\{A,B\}\le A^{1-\theta} B^{\theta}$, $\theta\in(0,1)$, we obtain
		\begin{align*}
			|Nf(\tau,t)| &\le C_m e^{-a(1-\theta)S} \int_{|\tau|}^{\infty} (1+\rho)^{-m\theta + n-2}\,d\rho \\
			&\le C_m e^{-a(1-\theta)S} \int_{0}^{\infty} (1+\rho)^{-m\theta + n-2}\,d\rho.
		\end{align*}
		Defining $\theta := \frac{\epsilon}{a}$ and choosing $m$ large enough such that 
		$m > \frac{a(n-1)}{\epsilon}$, the last integral converges to an absolute constant independent of $\tau$. This yields the desired estimate \eqref{Nf.decay}.
	\end{proof}
	
For the Fourier transform on the variable $t$ of the Tengstrand transform we have the following decay estimate, given the usual decay hypothesis on $f$, and also an holomorphic extension to a complex band.

\begin{lem}\label{lem:partial_holo}
Let $f\in\mathcal S(\HH_n)$ and $a>0$ such that for every $(z,t)\in\HH_n$ the spatial decay \eqref{hip.spatial.decay} holds. Then, given $\epsilon>0$, $\epsilon<a$, the Fourier transform 	$$Nf(\tau, \hat{\lambda}) = \int\limits_{\mathbb{R}} e^{i\lambda t} Nf(\tau,t) dt, \qquad (\tau,\lambda)\in \mathbb{R}^2$$ 
extends holomorphically to the complex band:
\begin{equation}
	\Omega_{a,\epsilon} = \{\lambda\in\mathbb{C}: |\text{Im}(\lambda)|<4(a-\epsilon)\},
\end{equation}
and for every compact subset $K \subset \Omega_{a,\epsilon}$ and every $\theta \in \left(0, 1 - \frac{\sup_K |\text{Im}(\lambda)|}{4(a-\epsilon)}\right)$, there exists a constant $C_{\epsilon, \theta, K} > 0$ such that:
\begin{equation}
	\left| Nf(\tau, \hat{\lambda}) \right| \le C_{\epsilon, \theta, K} e^{-(a-\epsilon)\theta \tau}, \quad \forall \tau \ge 0, \quad \forall \lambda \in K.
\end{equation}
\end{lem}

\begin{proof}
It suffices to prove the estimate for $\tau\ge0$, the case $\tau\le 0$ is analogous, replacing $\tau$ by $|\tau|$ throughout. By the previous Lemma \ref{lem:Nf_decay}, for each $0<\epsilon<a$, there exists $C_\epsilon > 0$ such that  \eqref{Nf.decay} holds. Let $\lambda \in \Omega_{a,\epsilon}$. We need to bound the expression
\begin{equation*}		
	\left| Nf(\tau, \hat{\lambda}) \right| \le \int_{\mathbb{R}} |Nf(\tau, t)| e^{|\text{Im}(\lambda)| |t|} \, dt \le C_\epsilon \int_{\mathbb{R}} e^{-(a-\epsilon)\sqrt{\tau^2 + 16t^2}} e^{|\text{Im}(\lambda)| |t|} \, dt.
\end{equation*}
For $\theta\in (0,1)$ we have that 
$$\theta \tau + (1-\theta) 4|t| \le \max\{\tau, 4|t|\} \le \sqrt{\tau^2 + 16t^2},$$ thus 
$$-(a-\epsilon)\sqrt{\tau^2 + 16t^2} \le -(a-\epsilon)\theta \tau - 4(a-\epsilon)(1-\theta)|t|. $$
This gives us 
\begin{equation*}		
	\left| Nf(\tau, \hat{\lambda}) \right| \le C_\epsilon e^{-(a-\epsilon)\theta \tau} \int_{\mathbb{R}} e^{-[4(a-\epsilon)(1-\theta) - |\text{Im}(\lambda)|]|t|} \, dt.		
\end{equation*}
Since $\lambda\in \Omega_{a,\epsilon}$ we have that $|\text{Im}(\lambda)| < 4(a-\epsilon)$. Then choose $\theta > 0$ sufficiently small such that $4(a-\epsilon)(1-\theta) - |\text{Im}(\lambda)| > 0$, so the integral converges absolutely and uniformly on compact subsets of $\Omega_{a,\epsilon}$.
\end{proof}

\subsection{Spectral inversion and a one-dimensional Hardy principle}

The following inversion formula is derived from the spectral decomposition established by Godoy and Saal (see Theorem 4.3 of \cite{GS1}, see also Proposition 4.2 of \cite{C} and Theorem 4.7 of \cite{GS4}). Rewriting their Plancherel decomposition in terms of the spherical transform $\mathcal{G}f$, we obtain an expansion for the partial Fourier transform of the Tengstrand transform in terms of Laguerre functions.

\begin{thm}\label{thm:inversion}
Let $f\in\mathcal{S}(\HH_n)$ and fix $\lambda\neq0$. Then, for $\tau\ge0$,
\begin{equation}\label{eq:inv_pos}
	Nf(\tau,\hat\lambda) = C_{n,p,q}\, |\lambda|^n e^{-\frac{|\lambda|}{4}\tau} \sum_{k\ge0} E(m^*)(\lambda,k+q) L_k^{(0)}\!\left(\frac{|\lambda|}{2}\tau\right),
\end{equation}
and for $\tau\le0$,
\begin{equation}\label{eq:inv_neg}
	Nf(\tau,\hat\lambda) = \widetilde{C}_{n,p,q}\, |\lambda|^n e^{-\frac{|\lambda|}{4}|\tau|} \sum_{k\ge0} \tilde E(m^{**})(\lambda,-k-p) L_k^{(0)}\!\left(\frac{|\lambda|}{2}|\tau|\right),
\end{equation}
where $C_{n,p,q}$ and $\widetilde{C}_{n,p,q}$ are dimensional constants, and the operator $E(m^*)$ acts on the spherical transform as
\begin{equation}\label{eq:Em}
	E(m^*)(\lambda,k+q) = \frac{1}{|\lambda|^{n-1}}\sum_{l=0}^{n-1}(-1)^l\binom{n-1}{l}\mathcal{G}f(\lambda,k+q-l),
\end{equation}
and $\tilde E(m^{**})$ is defined analogously for the negative branch.
\end{thm}

For $\alpha>-1$, the normalized Laguerre functions
$$\mathcal{L}_k^\alpha(t)=\left(\frac{\Gamma(k+1)}{\Gamma(k+\alpha+1)}\right)^{1/2}e^{-t/2}\,t^{\alpha/2}\,L_k^{(\alpha)}(t),\qquad t>0,\ k\in\mathbb{N}_0,$$
form an orthonormal basis of $L^2(\mathbb{R}_+,dt)$. In the inversion formula \eqref{eq:inv_pos} the expansion is written in terms of $L_k^{(0)}$, which corresponds to $\alpha=0$. Since $L_k^{(0)}(x)=e^{x/2}\mathcal{L}_k^0(x)$, the factor $e^{-|\lambda|\tau/4}$ in \eqref{eq:inv_pos} is absorbed into the normalized Laguerre functions, and the series takes the form
$$Nf(\tau,\hat\lambda) = C_{n,p,q}\, |\lambda|^n \sum_{k\ge0}E(m^*)(\lambda,k+q)\,\mathcal{L}_k^0\!\left(\frac{|\lambda|}{2}\tau\right),$$
to which the next Lemma applies with $\alpha=0$ and $x=\frac{|\lambda|}{2}\tau$. 
More precisely, we use the following Hardy-type uncertainty principle for Laguerre 
expansions with parameter $\alpha=0$, which follows from the Hermite case in $\RR^2$ 
(Theorem 1.4.7 of \cite{Th}, see also Theorem 9 of \cite{PST}).

 
\begin{lem}\label{lem:hardy1d}
Let $g(x)=\sum_{k\ge0} c_k \mathcal{L}_k^{0}(x)\in L^2(\RR_+,dx)$. Suppose that there exist constants $A,B>0$ and $l\ge0$ such that
$$|g(x)|\le C(1+x)^l e^{-Ax}, \qquad |c_k|\le C(1+k)^l e^{-Bk}.$$
If $$A\tanh\left(\frac{B}{2}\right)>\frac{1}{2},$$
then $g\equiv0$.
\end{lem}

\begin{proof}
Let $f$ be the radial function on $\RR^2$ defined by $f(x,y)=g(x^2+y^2)$. Since $f\in L^2_{\mathrm{rad}}(\RR^2)$ whenever $g\in L^2(\RR_+,dx)$, we may expand $f$ in the radial Hermite basis of $\RR^2$.
The radial subspace of the degree-$2k$ Hermite eigenspace of $\RR^2$ is one-dimensional, spanned by
$$\Phi_{2k}^{\mathrm{rad}}(x,y)=\frac{1}{\sqrt{\pi}}\,e^{-(x^2+y^2)/2}\,L_k^{(0)}(x^2+y^2)=\frac{1}{\sqrt{\pi}}\,\mathcal{L}_k^{0}(x^2+y^2).$$
Consequently, the expansion of $g$ in the basis $\{\mathcal{L}_k^{0}\}_{k\ge0}$ induces the radial Hermite expansion of $f$ in the basis $\{\Phi_{2k}^{\mathrm{rad}}\}_{k\ge0}$ with coefficients $\sqrt{\pi}\,c_k$:
$$f(x,y)=\sum_{k\ge0}\sqrt{\pi}\,c_k\,\Phi_{2k}^{\mathrm{rad}}(x,y).$$
Hence the Hermite coefficients of $f$ satisfy
$$|\langle f,\Phi_\alpha\rangle|=\sqrt{\pi}\,|c_k|\le C(1+k)^l e^{-Bk}=C(1+k)^l e^{-(B/2)(2k)},$$
for $\alpha$ of even total degree $|\alpha|=2k$, and vanish otherwise.
On the spatial side,
$$|f(x,y)|=|g(x^2+y^2)|\le C(1+x^2+y^2)^l e^{-A(x^2+y^2)}.$$
Thus the Gaussian spatial rate is $a=A$ and the spectral rate is $b=B/2$.
	
By the Hardy uncertainty principle for Hermite expansions in $\RR^2$ (Theorem 1.4.7 of \cite{Th}, see also Theorem 9 of \cite{PST}), $f\equiv0$ whenever
$$a\tanh b=A\tanh\left(\frac{B}{2}\right)>\frac{1}{2}.$$
Hence $g\equiv0$.
\end{proof}

The next Proposition gives us a Hardy-type result we need for the proof of the Main Theorem:

\begin{prop}\label{prop:Nf_vanishes}
Let $f\in\mathcal{S}(\HH_n)$ satisfy \eqref{hip.spatial.decay} and \eqref{hip.spectral.decay}. Then, for every $\lambda\neq0$ with
\begin{equation}\label{eq:tanh_threshold}
	a\tanh(b|\lambda|)>\frac{|\lambda|}{4},
\end{equation}
we have $Nf(\tau,\hat\lambda)=0$ for all $\tau\neq0$.
\end{prop}
\begin{proof}
Fix $\lambda\neq0$ satisfying \eqref{eq:tanh_threshold}. Consider the expansion \eqref{eq:inv_pos} for $\tau\ge0$. Set $x=\frac{|\lambda|}{2}\tau$, so that $\tau=\frac{2x}{|\lambda|}$.
By Lemma \ref{lem:partial_holo}, for each $0<\epsilon<a$ and each admissible $\theta$,
$$|Nf(\tau,\hat\lambda)|\le C_{\epsilon,\theta,K}e^{-(a-\epsilon)\theta\tau} = C_{\epsilon,\theta,K}e^{-\frac{2(a-\epsilon)\theta}{|\lambda|}x},$$
so the effective spatial rate in $x$ is $A_{\epsilon,\theta}=\frac{2(a-\epsilon)\theta}{|\lambda|}$.
From \eqref{hip.spectral.decay} and \eqref{eq:Em}, we evaluate the spectral decay of the operator $E$. The terms involve $\mathcal{G}f(\lambda, k+q-l)$ for $0 \le l \le n-1$. The spectral exponent is $\phi(k+q-l) = |2(k+q-l) + p - q| = |2k + n - 2l|$. Since $l$ is bounded by $n-1$, for large $k$ we have $|2k + n - 2l| \ge 2k - n + 2$. Since $n$ and $\lambda$ are fixed, the shift only contributes a constant factor $C_\lambda$. Thus,
		$$|E(m^*)(\lambda,k+q)|\le C_\lambda e^{-2b|\lambda|k},$$
so the effective spectral rate in $k$ is $B=2b|\lambda|$.
	
Applying Lemma \ref{lem:hardy1d} with these rates, we require $A_{\epsilon,\theta} \tanh(B/2) > 1/2$, which is equivalent to
$$\frac{2(a-\epsilon)\theta}{|\lambda|}\tanh(b|\lambda|)>\frac{1}{2} \iff (a-\epsilon)\theta\tanh(b|\lambda|)>\frac{|\lambda|}{4}.$$	Since we assumed $a\tanh(b|\lambda|)>\frac{|\lambda|}{4}$ in \eqref{eq:tanh_threshold}, we can choose $\epsilon>0$ sufficiently small and $\theta<1$ sufficiently close to $1$ such that this strict inequality holds. Lemma \ref{lem:hardy1d} then guarantees $Nf(\tau,\hat\lambda)=0$ for $\tau>0$.
The same argument applied to \eqref{eq:inv_neg} gives $Nf(\tau,\hat\lambda)=0$ for $\tau<0$ under the same condition. By continuity in $\tau$ from Lemma \ref{lem:Nf_decay}, $Nf(0,\hat\lambda)=0$.
\end{proof}

\subsection{Proof of Theorem \ref{thm:main}}

We are now in conditions to prove the Main Theorem \eqref{thm:main}.

\begin{proof}	Let $f\in\mathcal{S}(\HH_n)$ satisfy \eqref{hip.spatial.decay} and \eqref{hip.spectral.decay}, with $ab>1/4$.
Fix $\tau\neq0$. By Proposition \ref{prop:Nf_vanishes}, the function $\lambda\mapsto Nf(\tau,\hat\lambda)$ vanishes on the set
$$\Lambda = \{\lambda\neq0 : a\tanh(b|\lambda|)>|\lambda|/4\},$$
which contains an interval $(0,\lambda_0)$ with $\lambda_0>0$ small. By Lemma \ref{lem:partial_holo}, this function extends holomorphically to the band $\Omega_{a,\epsilon}$. Since it vanishes on a set with accumulation point, it vanishes identically on $\Omega_{a,\epsilon}$. Hence $Nf(\tau,\hat\lambda)=0$ for all $\lambda\in\mathbb{R}$ and all $\tau\neq0$.
	
By continuity in $\tau$, $Nf(0,\hat\lambda)=0$ as well. Therefore $Nf\equiv0$.
\end{proof}


The conclusion of Theorem \ref{thm:main} is stated in terms of the Tengstrand transform $Nf$ rather than $f$ itself. This is natural, since $N$ integrates over the orbits of $U(p,q)$ and its kernrl on $\mathcal{S}(\HH_n)$ is non-trivial: a function whose integral over  every orbit vanishes satisfies $Nf\equiv0$ without being identically zero. For $U(p,q)$-invariant functions, however, the Tengstrand 
transform is injective, as $N'$ is a homeomorphism between 
$\mathcal{H}_n'$ and $\mathcal{S}'(\HH_n)^{U(p,q)}$. In that case $Nf\equiv0$ does imply  $f\equiv0$.

For a $U(p,q)$-invariant tempered distribution $\mu$ with sufficient spatial decay, the spherical transform can be naturally defined by $\mathcal{G}\mu(\lambda,k):=\langle\mu, S_{\lambda,k}\rangle$.

\begin{cor}\label{cor:invariant}
Let $\mu\in\mathcal{S}'(\HH_n)^{U(p,q)}$ be a $U(p,q)$-invariant tempered distribution, and let $T\in\mathcal{H}_n'$ be the unique distribution such that
$$\langle\mu,f\rangle=\langle T,Nf\rangle,\qquad f\in\mathcal{S}(\HH_n).$$
Suppose that $T$ is a regular distribution induced by a continuous function (which we still denote by $T$) satisfying the pointwise spatial bound
\begin{equation}\label{eq:cor_spatial}
	|T(\tau,t)|\le Ce^{-a\sqrt{\tau^2+16t^2}}, \qquad (\tau,t)\in\RR^2,
\end{equation}
for some $a>0$. Asume further that the spherical transform of $\mu$ (which is well-defined due to the exponential decay of $T$) satisfies
\begin{equation}\label{eq:cor_spectral}
	|\mathcal{G}\mu(\lambda,k)|\le Ce^{-b|\lambda|\phi(k)},\qquad (\lambda,k)\in\Sigma^{\ast},
\end{equation}
where $\phi(k)=|2k+p-q|$. If
\begin{equation}\label{eq:cor_threshold}
		ab>\frac14,
\end{equation}
then $\mu\equiv0$.
\end{cor}

\begin{proof}
By the homeomorphism $N':\mathcal{H}_n'\to\mathcal{S}'(\HH_n)^{U(p,q)}$, it suffices to prove $T\equiv0$.
Since $T$ is a continuous function satisfying the exponential decay bound \eqref{eq:cor_spatial}, it inherits all the spatial analytic properties of the Tengstrand transform of a Schwartz function. In particular, the holomorphic extension of the partial Fourier transform $T(\tau,\hat\lambda)$ to the complex band $\Omega_{a,\epsilon}$ (Lemma \ref{lem:partial_holo}) holds identically for $T$
Furthermores, the spectral decay hypothesis \eqref{eq:cor_spectral} provides the same bounds for the Laguerre expansion coefficients of $T(\tau,\hat\lambda)$ as in the proof of Theorem \ref{thm:main}. The properties of the inversion formula from Theorem \ref{thm:inversion} translate to this setting.
Applying Proposition \ref{prop:Nf_vanishes} to the function $T$, we obtain $T(\tau,\hat\lambda)=0$ for all $\tau\neq0$ and all $\lambda$ in the threshold interval. By analytic continuation, $T(\tau,\hat\lambda)$ vanishes identically on the band $\Omega_{a,\epsilon}$, implying $T(\tau,t)=0$ for $\tau\neq0$ and all $t\in\RR$. By continuity, $T\equiv0$ on $\RR^2$.
	
Since $N'$ is a homeomorphism and $T\equiv0$, it follows that $\mu\equiv0$.
\end{proof}


\section{Sharpness and further remarks}

\subsection{Remarks on the critical case $ab = 1/4$}

In the classical Hardy uncertainty principle, as well as in its generalization for the Gelfand pair $(\HH_n, U(n))$ obtained by Thangavelu \cite{Th}, the critical threshold $ab = 1/4$ is characterized by specific extremal functions. For the definite $U(n)$ action on $\HH_n$, these extremals are precisely the constant multiples of the heat kernel $p_s(z,t)$ associated with the positive sub-Laplacian $\mathcal{L} = \sum_{j=1}^n (X_j^2 + Y_j^2)$

It is natural to ask whether a similar characterization holds for the critical case $ab=1/4$ in Theorem \ref{thm:main}. However, the reduction to the one-dimensional Laguerre expansion through the Tengstrand transform is inherently blind to this threshold. Indeed, if we assume $ab = 1/4$, we have $a = \frac{1}{4b}$. Substituting this into the necessary condition \eqref{eq:tanh_threshold} of Proposition \ref{prop:Nf_vanishes} yields
\begin{equation*}
	\frac{1}{4b}\tanh(b|\lambda|) > \frac{|\lambda|}{4} \quad \implies \quad \tanh(b|\lambda|) > b|\lambda|.
\end{equation*}
Since $\tanh(x) < x$ for all $x>0$, this strict inequality is never satisfied for any $\lambda \neq 0$. The critical one-dimensional threshold is only approached asymptotically as $\lambda \to 0$, meaning the slicing technique in the central variable cannot capture the equality case $ab=1/4$ globally on $\HH_n$.

Furthermores, the structural differences of the generalized Gelfand pair $(\HH_n, U(p,q))$ suggest that the extremals, if they exist in a classical sense, must be of a different nature. The differential operator $L$ defining the spherical distributions $S_{\lambda,k}$ is ultrahyperbolic, possessing signature $(2p,2q)$. Consequently, the heat equation $\partial_s u = L u$ is ill-posed, and there is no classical, everywhere-positive heat kernel that exhibits the required exponential decay in all spatial directions. The exact characterization of the distributions saturating the threshold $ab = 1/4$ for the indefinite action of $U(p,q)$ thus remains an open question.

\subsection{Existence of non-trivial functions and sharpness of the threshold}

To show that Theorem \ref{thm:main} is not vacuously true, and to demonstrate the sharpness of the threshold condition in Proposition \ref{prop:Nf_vanishes}, we can construct a non-trivial Schwartz function that exactly saturates the critical bound. We consider the lowest dimensional case $p=q=1$, so that $\HH_n = \HH_2$.

Let $f(z,t) = e^{-c(|z_1|^2+|z_2|^2)} g(t)$, where $c>0$ and $g \in \mathcal{S}(\RR)$ is chosen to have rapid decay (e.g., $g(t) = e^{-K t^2}$ for $K$ sufficiently large). Since $B(z) = |z_1|^2 - |z_2|^2$, the Kor\'anyi pseudo-norm satisfies
$$d(z,t)^2 = \sqrt{(|z_1|^2 - |z_2|^2)^2 + 16t^2} \le |z_1|^2 + |z_2|^2 + 4|t|.$$
By the rapid decay of $g(t)$, the spatial decay of $f$ is dominated by the Gaussian factor in $z$, yielding an efffective spatial rate $a = c$.

To evaluate the spectral rate, we compute the Tengstrand transform of $f$. Integrating over the angular variables, the function $Mf$ depends only on $\rho = |z_1|^2 + |z_2|^2$, giving $Mf(\rho,\tau,t) = e^{-c\rho}g(t)$. Since $p=q=1$, the Jacobian exponents in the Tengstrand integral vanish ($p-1=0$ and $q-1=0$). The transform reduces to:
$$Nf(\tau,t) = \int_{|\tau|}^\infty e^{-c\rho} g(t) \, d\rho = \frac{1}{c} e^{-c|\tau|} g(t).$$
Taking the Fourier transform in the central variable yields $Nf(\tau,\hat\lambda) = \frac{1}{c} e^{-c|\tau|} \hat{g}(\lambda)$.

We now determine the spectral decay by expanding  $e^{-c|\tau|}$ in the Laguerre basis of the inversion formula. Changing variables to $x = \frac{|\lambda|}{2}|\tau|$, it becomes $e^{-\frac{2c}{|\lambda|}x}$. The expansion coefficients $c_k$ in the basis $\{e^{-x/2} L_k^{(0)}(x)\}$ are given by the standard Laplace transform of Laguerre polynomials:
$$c_k = \int_0^\infty e^{-\left(\frac{2c}{|\lambda|} + \frac{1}{2}\right)x} L_k^{(0)}(x) \, dx = \frac{2|\lambda|}{4c+|\lambda|} \left( \frac{4c-|\lambda|}{4c+|\lambda|} \right)^k.$$
Thus, the spectral decay is governed by the factor $e^{-2b|\lambda|k} = \left( \frac{4c-|\lambda|}{4c+|\lambda|} \right)^k$. 

Using this explicit value to evaluate the threshold function from Proposition \ref{prop:Nf_vanishes}, we obtain:
$$\tanh(b|\lambda|) = \frac{1 - e^{-2b|\lambda|}}{1 + e^{-2b|\lambda|}} = \frac{1 - \frac{4c-|\lambda|}{4c+|\lambda|}}{1 + \frac{4c-|\lambda|}{4c+|\lambda|}} = \frac{2|\lambda|}{8c} = \frac{|\lambda|}{4c}.$$
Multiplying by the spatial rate $a=c$, we conclude:
$$a\tanh(b|\lambda|) = c \left(\frac{|\lambda|}{4c}\right) = \frac{|\lambda|}{4}.$$

This exact equality shows that our function lies precisely on the boundary of the uniqueness regime for every $\lambda \neq 0$. Consequently, any slight relaxation of the decay conditions ($ab \le 1/4$) admits an abundance of non-trivial functions, confirming both the validity of the theorem and the optimal nature of the estimates.

\end{document}